\documentclass{amsart}

\usepackage{amsmath,amsthm,amssymb,amscd,enumerate,mathtools,enumitem,tikz-cd,bm}
\usepackage{amsfonts}
\usepackage{rotating}
\usepackage{euscript}
\IfFileExists{pst-node.sty}{\usepackage{pst-node}}{}
\usepackage{epsfig,verbatim}

\def\be{\begin{equation}}
\def\ee{\end{equation}}

\def\phi{{\varphi}}

\def\deg{{\rm deg\,}}

\def\Gal{{\rm Gal\,}}

\def\bp{\begin{proposition}}
\def\ep{\end{proposition}}
\newtheorem{zzz}{Theorem}
\newtheorem{yyy}{Corollary}
\def\bt{\begin{theorem}}
\def\et{\end{theorem}}
\def\br{\begin{remark}}
\def\er{\end{remark}}
\def\be{\begin{equation}}
\def\bee{\begin{equation*}}

\def\ee{\end{equation}}
\def\eee{\end{equation*}}
\def\bl{\begin{lemma}}
\def\el{\end{lemma}}
\def\bc{\begin{corollary}}
\def\ec{\end{corollary}}

\def\bd{\begin{definition}}
\def\ed{\end{definition}}

\def\hat{\widehat}

\newtheorem{theorem}{Theorem}[section]
\newtheorem{lemma}[theorem]{Lemma}
\newtheorem{definition}[theorem]{Definition}
\newtheorem{corollary}[theorem]{Corollary}
\newtheorem{proposition}[theorem]{Proposition}
\newtheorem{problem}[theorem]{Problem}

\theoremstyle{definition}

\theoremstyle{definition}
\newtheorem{remark}[theorem]{Remark}
\def\bpr{\begin{problem}}
\def\epr{\end{problem}}

\newcommand{\PP}{\mathbb P^1}
\newcommand{\orb}{\mathcal O}
\newcommand{\Per}{\operatorname{Per}}
\newcommand{\proj}{\mathrm{pr}}
\newcommand{\Kbar}{\overline K}

\mathtoolsset{showonlyrefs}

\title[Intersections of orbits of rational functions]{On intersections of orbits of rational functions}
\author[F. Pakovich]{Fedor Pakovich}
\thanks{This research was supported by ISF Grant No. 1092/22}
\address{Department of Mathematics,
Ben Gurion University of the Negev, P.O.B. 653, Beer Sheva, 8410501, Israel}
\email{pakovich@math.bgu.ac.il}
\date{}

\begin{document}

\begin{abstract}
Let $A$ and $B$ be complex rational functions of degree at least two. We show that if an orbit
of $A$ has infinitely many points in common with an orbit of $B$,
then $A$ and $B$ have a common iterate.
\end{abstract}

\maketitle

\section*{Introduction}

For a rational function $F\in\mathbb C(z)$, we denote
by $d_F$ its degree, by $F^m$ its $m$th iterate, and by
$$\orb_F(x)=\{F^m(x):m\ge0\}$$ the forward orbit of a point
$x\in\PP(\mathbb C)$. 
Let $A$ and $B$ be rational functions of degree at least two. 
We are interested in the following question. When can an orbit of $A$
and an orbit of $B$ have infinitely many points in common? If the
functions have a common iterate, that is, if $A^p=B^q$ for some
$p,q\ge1$, then such orbits clearly exist. In this paper we prove that
this is the only possibility.

\begin{zzz}\label{thm:main}
Let $A$ and $B$ be complex rational functions of degree
at least two such that an orbit of $A$ has an infinite
intersection with an orbit of $B$.
Then $A$ and $B$ have a common iterate.
\end{zzz}

An interesting consequence of this theorem is the following.

\begin{yyy}
Let $A$ and $B$ be rational functions of degree at least two. If their
postcritical sets have infinite intersection, then $A$ and $B$ have a
common iterate.
\end{yyy}

Indeed, the postcritical set of a function $F$ is the finite union of
the forward orbits of its critical values. Thus for some critical value $x_0$ of $A$ and some critical value
$y_0$ of $B$, the
intersection $\orb_A(x_0)\cap\orb_B(y_0)$ is infinite.

Ghioca, Tucker, and Zieve proved Theorem~\ref{thm:main}
for polynomials, first in the case of equal degrees~\cite{GTZ1}
and then in the general case~\cite{GTZ}. 
For rational functions, Theorem~\ref{thm:main} was proved in the case
where both $A$ and $B$ are \emph{tame}~\cite[Theorem~1.2]{PakJ}.
A function $A$ is called tame if the curve $A(x)=A(y)$ has no component
of genus zero or one other than the diagonal. In particular, this
settles the question for generic rational functions of degree at least
four, since such functions are tame. Another result~\cite[Theorem~1.5]{PakJ}
states that if an orbit of $A$ has infinite intersection with an orbit
of $B$, then $d_A$ and $d_B$ have the same prime divisors. Here $A$ and
$B$ are arbitrary. Theorem~\ref{thm:main} also holds when at least one
of $A$ and $B$ is special~\cite[Theorem~1.6]{PakJ}, that is, when it
is a Latt\`es map or is conjugate to one of the functions $z^{\pm d}$,
$\pm T_d$, where $T_d$ is the Chebyshev polynomial.
Wang~\cite{Wang} proved the
assertion of Theorem~\ref{thm:main} for finite Blaschke products. 

The orbit intersection problem has also been studied
in other settings. For rational functions $A$ and $B$
over the function field of a curve, DeMarco and Ghioca~\cite[Theorem~1.7]{DG}
proved, under certain additional hypotheses on the pairs
$(A,x_0)$ and $(B,y_0)$, that the intersection
$\orb_A(x_0)\cap\orb_B(y_0)$ is finite when the degrees
of the functions are multiplicatively independent, that is,
when $d_A^i\ne d_B^j$ for all $i,j\ge1$. An analogue of the problem for semigroups of rational
functions was studied in~\cite{CM} in terms of amenability. The connection
with reversible and amenable semigroups is also discussed
in~\cite[Sections~4--5]{Conj}.

Finally, we note the connection between the orbit intersection problem
and the dynamical Mordell--Lang conjecture~\cite{GT}
(see~\cite{BGT,GTZ1,GTZ}). Consider the diagonal \linebreak 
$\Delta\subset\PP\times\PP$. For the map
$$
   (A,B)\colon(x,y)\mapsto(A(x),B(y)),
$$
the conjecture predicts that for any $x_0,y_0\in\PP(\mathbb C)$, the
set of all $k\ge0$ for which $$(A^k(x_0),B^k(y_0))\in\Delta$$ is the
union of a finite set and finitely many arithmetic progressions. If the
orbit of $(x_0,y_0)$ under $(A,B)$ has infinite intersection with the
diagonal, then the conjecture implies that $A^r=B^r$ for some $r\ge1$.
In the hypothesis of Theorem~\ref{thm:main}, however,
the equality $A^m(x_0)=B^n(y_0)$ is considered for
independently varying $m$ and $n$.
Even if we pass to the map $(A^i,B^j)$ with $i,j\ge1$ and
shift the initial points along their orbits, we obtain only
pairs of the form $(m_0+ik,n_0+jk)$. Since Theorem~\ref{thm:main} assumes no such
relation between the indices, it is not a direct consequence of
the conjecture.

Our approach to the proof of Theorem~\ref{thm:main} may be described as
follows. By~\cite[Theorem~1.6]{PakJ}, we may assume that $A$ and $B$
are non-special. As in~\cite{PakJ}, we begin with the following
observation. Let $K\subset\mathbb C$ be a finitely generated extension
of $\mathbb Q$ over which $A$, $B$, $x_0$, and $y_0$ are defined.
If the set $\orb_A(x_0)\cap\orb_B(y_0)$ is infinite, then for all
$m,n\ge1$ the curve
\[
   C_{m,n}\colon\quad A^m(x)=B^n(y)
\]
has infinitely many $K$-points and hence, by Faltings'
theorem~\cite{Faltings}, has a component of genus at most one.

We next use the results of~\cite{PakM}, which describe, for a non-special
function $A$, those holomorphic maps $U\colon S\to\PP$ from a compact
Riemann surface $S$ to the Riemann sphere for which the curve
$$A^m(x)=U(y)$$ in $\PP\times S$ has a component of genus at most one
for every $m\ge1$. Applying these results to the projections of those
components of the curves $C_{m,n}$ that contain infinitely many $K$-points arising from
the orbit intersection, we show that for every $n\ge1$ and all $m\ge m_0(n)$ the
curve $C_{m,n}$ has an irreducible component $C_{m,n}^{*}$ defined over $K$
whose projection onto the first coordinate has degree bounded by a
number $D_A$ depending only on $A$. In~\cite{PakJ} the same results
were applied to the functions $U=B^n$ themselves, yielding restrictions
on the degrees of $A$ and $B$~\cite[Theorem~1.5]{PakJ}.

The rest of the argument differs from that in~\cite{PakJ}
and relies on the following result: if $A$ and $B$ are
non-special rational functions of degree at least two
whose sets of periodic points $\Per(A)$ and $\Per(B)$
coincide, then $A$ and $B$ have a common iterate. 
This is the implication $(5)\Rightarrow(1)$ in~\cite[Theorem~5.1]{Ye},
where it is deduced from results of Baker and DeMarco~\cite{BD}, Yuan
and Zhang~\cite{YZ2}, Levin~\cite{Lev}, and Levin and Przytycki~\cite{LP}.

The final step in the proof of Theorem~\ref{thm:main} is to verify
directly the inclusion $\Per(A)\subseteq\Per(B)$, which by symmetry
implies $\Per(A)=\Per(B)$. Specifically, we show that if $t$ is a
periodic point of $A$, then, after adjoining $t$ to $K$ and taking $m$
to be a multiple of its period, we can find on the component $C_{m,n}^{*}$
constructed above a point $(t,s_n)$ such that $B^n(s_n)=A^m(t)=t$ and
the degree of $s_n$ over $K$ is at most $D_A$. Since such a point exists for every $n$, a canonical
height argument allows us to conclude that $t$ is
periodic for $B$.

\section{Proof of Theorem~\ref{thm:main}}\label{sec:prelim}

\subsection{Fiber products and a criterion for bounded genus}

Let $A$ be a rational function of degree at least two, $S$ a compact
Riemann surface, and $U\colon S\to\PP$ a nonconstant holomorphic map.
For $r\ge1$, consider the curve
\[
    T_r(U)=\{(x,s)\in\PP\times S:A^r(x)=U(s)\}
\]
and let $g_r(U)$ denote the minimum of the genera of
its irreducible components. The desingularizations of
these components are precisely the components of the
fiber product of $A^r$ and $U$ in the sense
of~\cite[Section~2.2]{PakM}. 

We shall use the following result (see \cite[Theorem~3.4]{PakM}).

\begin{zzz}\label{thm:criterion}
Let $A$ be a non-special rational function of degree at least two.
Then there exists a rational Galois covering $X_A\colon\PP\to\PP$,
depending only on $A$, with the following property: if $S$ is a compact
Riemann surface and $U\colon S\to\PP$ is a holomorphic map of degree at
least two, then the sequence $g_r(U)$, $r\ge1$, is bounded if and only if
$S\simeq\PP$ and, for some $\ell\ge1$ and a holomorphic map $V\colon\PP\to S$, the
 diagram 
\begin{equation}\label{com}
\begin{tikzcd}[column sep=4em,row sep=1.4em]
 \PP \arrow[r,"V"] \arrow[d,"X_A"'] & S \arrow[d,"U"]\\
 \PP \arrow[r,"A^\ell"'] & \PP 
\end{tikzcd}
\end{equation}
commutes.
\end{zzz}

In the notation of~\cite{PakM}, the function $X_A$ is the universal
covering $\theta_{\mathcal O^A_0}$ of the orbifold $\mathcal O^A_0$
on the sphere canonically associated with $A$
\cite[Theorem~2.13]{PakM}. Consequently, the number
\[
                        D_A=\deg X_A
\]
depends only on $A$. Note that if $A$ is not a generalized Latt\`es map
in the sense of~\cite{PakM}, then one can take $X_A=\mathrm{id}$,
in which case $D_A=1$.

Theorem~\ref{thm:criterion} yields the following corollary.

\begin{corollary}\label{lem:degree}
Let $A$, $S$, and $U$ be as in Theorem~\ref{thm:criterion}. If
the sequence $g_r(U)$, $r\ge1$, is bounded and all the curves $T_r(U)$,
$r\ge1$, are irreducible, then
\begin{equation}\label{eq:degree}
                         \deg U\mid D_A .
\end{equation}
\end{corollary}

\begin{proof}
Let $Z_r$ be the desingularization of the irreducible
curve $T_r(U)$, and let $\pi_r\colon Z_r\to\PP$ be the
holomorphic map induced by the projection $(x,s)\mapsto x$.
Then $\deg\pi_r=\deg U$. Since diagram~\eqref{com} commutes
for some $\ell\ge1$ and $V$, the universal property of the
fiber product~\cite[Section~2.2]{PakM} gives a holomorphic
map $w\colon\PP\to Z_\ell$ for which $X_A=\pi_\ell\circ w$.
Consequently,
\[
    D_A=\deg X_A=\deg\pi_\ell\cdot\deg w
    =\deg U\cdot\deg w. \qedhere
\]
\end{proof}

\subsection{Heights over finitely generated fields and a criterion for periodicity}\label{sec:backward}

Let $K$ be a field finitely generated over $\mathbb Q$, and let $B\in K(z)$
be a rational function of degree $d_B\ge2$. The results of
Moriwaki~\cite{Moriwaki} imply the existence of a function
$\hat h_B\colon\PP(\Kbar)\to\mathbb R_{\ge0}$, called the canonical
height of $B$, with the following properties
(see \cite[Section~6.1.3, Proposition~6.1.4, and Theorem~5.3.1]{YZ}).

\begin{itemize}
\item[(a)] The equality $$\hat h_B(B(s))=d_B\,\hat h_B(s)$$ holds for all $s\in\PP(\Kbar)$.
\item[(b)] For any $M\in\mathbb R$ and $e\ge1$, the set
\[
    \{s\in\PP(\Kbar):\hat h_B(s)\le M,\ [K(s):K]\le e\}
\]
is finite.
\end{itemize}

Recall that a point $t$ is called \emph{periodic} for $B$ if
$B^k(t)=t$ for some $k\ge1$. The least such $k$ is called its period.
Properties (a) and~(b) imply the following criterion for periodicity.

\begin{lemma}\label{lem:backward}
Let $B\in K(z)$, $d_B\ge2$, and $t\in\PP(K)$. Suppose that
there exist a constant $D$ and an infinite set $N$ of positive integers
with the following property. For each $n\in N$ there is a point
$s_n\in\PP(\Kbar)$ such that
\[
            B^n(s_n)=t\qquad\text{and}\qquad [K(s_n):K]\le D .
\]
Then $t$ is periodic for $B$.
\end{lemma}

\begin{proof}
Since $B^n(s_n)=t$, it follows from~(a) that
\[
   \hat h_B(s_n)=\frac{\hat h_B(t)}{d_B^{\,n}}\le\hat h_B(t)
   \qquad\text{for all } n\in N.
\]
Thus the heights and degrees of all the points $s_n$, $n\in N$, are
bounded, and by property~(b) only finitely many of these points are
distinct. Since $N$ is infinite, there exist $i<j$ in $N$ for which
$s_i=s_j$. Then
\[
         B^{j-i}(t)=B^{j-i}\bigl(B^i(s_i)\bigr)=B^j(s_i)=B^j(s_j)=t,
\]
so $t$ is periodic for $B$.
\end{proof}

\subsection{The curves $C_{m,n}$ and their analysis}\label{sec:curves}

Let $K\subset\mathbb C$ be a finitely generated field extension of $\mathbb Q$,
let $A,B\in K(z)$ be rational functions of degree at least two, and let
$x_0,y_0\in\PP(K)$. For $m,n\ge1$, consider the algebraic curve
\[
 C_{m,n}=\{(x,y)\in\PP\times\PP:A^m(x)=B^n(y)\}
\]
and denote by $\proj_1$ and $\proj_2$ the projections of $\PP\times\PP$ onto
the first and second factors. The curve $C_{m,n}$ is defined over $K$.
If the set $\orb_A(x_0)\cap\orb_B(y_0)$ is infinite, then for all $m,n\ge1$
the curve $C_{m,n}$ contains infinitely many $K$-points of the form
\begin{equation}\label{eq:hits}
   P_{i,j}=\bigl(A^{i-m}(x_0),\,B^{j-n}(y_0)\bigr),
   \qquad\text{where}\quad A^i(x_0)=B^j(y_0),\ \ i\ge m,\ j\ge n .
\end{equation}

For $r\ge1$, set
\[
    \alpha_r(x,y)=(A^r(x),y).
\]
Clearly,
\[
    \alpha_r^{-1}(C_{m,n})=C_{m+r,n}.
\]
The number of irreducible components of $C_{m,n}$ is nondecreasing in $m$
and does not exceed $d_B^n$. Therefore, for each $n\ge1$ there exists
$m_0=m_0(n)$ such that for all $m\ge m_0$ and $r\ge1$ the preimage
$\alpha_r^{-1}(\Gamma)$ of every irreducible component $\Gamma$ of $C_{m,n}$ is
irreducible.

The main result needed for the proof of Theorem~\ref{thm:main} is the
following proposition.

\begin{proposition}\label{prop:component}
Suppose that $A$ is non-special and the set $\orb_A(x_0)\cap\orb_B(y_0)$
is infinite. Then for each $n\ge1$ and all $m\ge m_0(n)$ the curve
$C_{m,n}$ has an irreducible component $C_{m,n}^{*}$ defined over $K$ for which the
degree of the projection $\proj_1|_{C_{m,n}^{*}}\colon C_{m,n}^{*}\to\PP$ divides $D_A$.
\end{proposition}

\begin{proof}
The curve $C_{m,n}$ contains infinitely many points $P_{i,j}$ of the
form~\eqref{eq:hits}, so infinitely many of them lie on one of its
irreducible components $C_{m,n}^{*}$. This component is defined over $K$.
Indeed, for any $\sigma\in\Gal(\Kbar/K)$, the curve $\sigma(C_{m,n}^{*})$ is an
irreducible component of $C_{m,n}$ and contains all the $K$-points of $C_{m,n}^{*}$.
Thus the irreducible curves $C_{m,n}^{*}$ and $\sigma(C_{m,n}^{*})$ have infinitely many
points in common and hence coincide. Let $\nu\colon E\to C_{m,n}^{*}$ be the
desingularization of $C_{m,n}^{*}$, written in coordinates as
\[
    \nu(e)=(p(e),q(e)),
\]
where $p,q\colon E\to\PP$.

For $r\ge1$, set $$W_r=\alpha_r^{-1}(C_{m,n}^{*}).$$  Since $m\ge m_0(n)$, the
curve $W_r$ is irreducible. It is defined over $K$ since $C_{m,n}^{*}$ and
$\alpha_r$ are defined over $K$. Moreover, $W_r$ contains infinitely many
$K$-points. Indeed, $C_{m,n}^{*}$ contains infinitely many points $P_{i,j}$ with
$i\ge m+r$, and each of them is the image of the point
\[
    \bigl(A^{i-m-r}(x_0),B^{j-n}(y_0)\bigr)\in W_r(K)
\]
under $\alpha_r$. By Faltings' theorem~\cite[Theorem~3, p.~205]{Faltings},
we have $g(W_r)\le1$.

Denote by $Y_r$ the desingularization of $W_r$ and observe that
$Y_r$ can be identified with the fiber product of $A^r$ and $p$
in the sense of~\cite[Section~2.2]{PakM}.
Indeed, a point $(x,y)$ lies on $W_r$ if and only if $(A^r(x),y)\in C_{m,n}^{*}$.
Since $\nu(E)=C_{m,n}^{*}$, this is equivalent to $$A^r(x)=p(e)\qquad {\rm  and}\qquad  y=q(e)$$
for some $e\in E$. Therefore the map
\[
    T_r(p)=\{(x,e)\in\PP\times E:A^r(x)=p(e)\}
    \longrightarrow W_r,\qquad (x,e)\longmapsto(x,q(e)),
\]
maps the curve $T_r(p)$ onto $W_r$.
Moreover, if $\Sigma\subset C_{m,n}^{*}$ is a finite set of points outside which $\nu$ is an
isomorphism, then outside the finite set $\alpha_r^{-1}(\Sigma)$ the inverse
map is given by
\[
    (x,y)\longmapsto\bigl(x,\nu^{-1}(A^r(x),y)\bigr).
\]
Consequently, $T_r(p)$ is irreducible and its desingularization is
isomorphic to $Y_r$. Hence
\[
    g_r(p)=g(W_r)\le1\qquad\text{for all }r\ge1.
\]

\pagebreak

If $\deg p\ge2$, Corollary~\ref{lem:degree} applied
with $S=E$ and $U=p$ implies that $\deg p$ divides $D_A$. If $\deg p=1$,
this divisibility is clear. Since $p=(\proj_1|_{C_{m,n}^{*}})\circ\nu$ and $\nu$
has degree one, the degree of the projection $\proj_1|_{C_{m,n}^{*}}$ equals $\deg p$
and hence divides $D_A$.
\end{proof}

\subsection{Completion of the proof}\label{sec:proof}

Assume that the set $\orb_A(x_0)\cap\orb_B(y_0)$ is infinite. If at
least one of the functions $A$ and $B$ is special, then they have a
common iterate by~\cite[Theorem~1.6]{PakJ}. Thus we may assume that
both functions are non-special. As noted in the introduction, it
suffices to prove the inclusion $\Per(A)\subseteq\Per(B)$.

Let $t$ be a periodic point of $A$ and let $k$ be its period. Let
$K\subset\mathbb C$ be a field finitely generated over $\mathbb Q$
containing the coefficients of $A$ and $B$ and the points $x_0$, $y_0$,
and $t$. Fix $n\ge1$ and choose $m\ge m_0(n)$ divisible by $k$. Let $C_{m,n}^{*}$
be the component of $C_{m,n}$ from Proposition~\ref{prop:component},
and let $\nu\colon E\to C_{m,n}^{*}$, $p$, and $q$ be as in
Subsection~\ref{sec:curves}. Choose a point $e\in E$ such that $p(e)=t$ and
set $s_n=q(e)$. Since
\[
    (t,s_n)=\nu(e)\in C_{m,n}^{*}\subseteq C_{m,n},
\]
we have
\[
      B^n(s_n)=A^m(t)=t .
\]
In particular, $s_n\in\PP(\Kbar)$. Further, since $C_{m,n}^{*}$ is defined over
$K$ and $t\in\PP(K)$, for any $\sigma\in\Gal(\Kbar/K)$ the point
$(t,\sigma(s_n))$ lies on $C_{m,n}^{*}$. All points of $C_{m,n}^{*}$ with first coordinate
$t$ lie in the set $\nu(p^{-1}(t))$, which consists of at most
$\deg p=\deg(\proj_1|_{C_{m,n}^{*}})$ points. Therefore,
\[
      [K(s_n):K]\le\deg(\proj_1|_{C_{m,n}^{*}})\le D_A .
\]
Thus for each $n\ge1$ there exists a point $s_n\in\PP(\Kbar)$ such that
$B^n(s_n)=t$ and $[K(s_n):K]\le D_A$, and by Lemma~\ref{lem:backward}
the point $t$ is periodic for $B$.\qed

\medskip

\noindent\textbf{AI use statement.}
Although the author conceived and wrote this paper himself, he benefited from discussions with and suggestions from ChatGPT-6.3 Astra.

\end{document}